\documentclass[10pt]{amsart}

\usepackage[T1]{fontenc}
\usepackage{lmodern}
\usepackage{amssymb}
\usepackage[
  paperwidth=7in, paperheight=10in,
  textwidth=30pc, textheight=584pt,
  top=1in, hcentering
]{geometry}
\usepackage{microtype}
\DeclareMicrotypeSet*[expansion]{papertext}{encoding={T1},family={rm*}}
\usepackage{needspace}
\usepackage[hidelinks,bookmarksnumbered]{hyperref}
\hypersetup{
  pdftitle={A recursion-theoretic proof of Woodin's relative truth-table jump theorem},
  pdfauthor={Liang Yu and Xuanheng Zhao},
  pdfkeywords={Truth-table reducibility, Turing jump, Kreisel's basis theorem}
}

\newtheorem{theorem}{Theorem}[section]
\newtheorem{lemma}[theorem]{Lemma}
\newtheorem{proposition}[theorem]{Proposition}

\newcommand{\HYP}{\mathrm{HYP}}
\newcommand{\ttrel}[1]{\mathrm{tt}(#1)}
\newcommand{\concat}{\mathbin{\raisebox{0.4ex}{\(\smallfrown\)}}}
\DeclareMathOperator{\Succ}{Succ}

\title[Woodin's relative truth-table jump theorem]
  {A recursion-theoretic proof of Woodin's\\
   relative truth-table jump theorem}
\author{Liang Yu}
\author{Xuanheng Zhao}
\address{School of Mathematics, Nanjing University, Nanjing, Jiangsu 210093, China}
\email[Liang Yu]{\href{mailto:yuliang.nju@gmail.com}{yuliang.nju@gmail.com}}
\email[Xuanheng Zhao]{\href{mailto:xuanheng21@gmail.com}{xuanheng21@gmail.com}}


\begin{document}

\begin{abstract}
We give an elementary proof of Woodin's relative truth-table version of
the Posner--Robinson theorem for the Turing jump. The same method yields
one-sided analogues for the hyperjump and, under projective determinacy,
for the $Q_{2n+1}$-jumps with $n\geq 1$.
\end{abstract}

\maketitle

\subsection*{Declaration of AI use}
The authors developed the proofs with the assistance of OpenAI's GPT-6.2.
They have checked the manuscript and take full responsibility for its contents.

\section{Turing jump}

The Posner--Robinson theorem~\cite{posner-robinson} implies that for each
noncomputable real $x$ there is a real $z$ such that $x\oplus z\equiv_T z'$.
Woodin~\cite{woodin} obtained a truth-table version outside the hyperarithmetic
reals. We prove the following formulation. Write $\HYP$ for the class of
hyperarithmetic reals.

\begin{theorem}[Woodin]\label{thm:woodin-tt}
For every $x\in 2^\omega$ with $x\notin\HYP$, there exists $z\in 2^\omega$
such that $x\equiv_{\ttrel{z}} z'$.
\end{theorem}

We identify a real in $2^\omega$ with a subset of $\omega=\{0,1,\ldots\}$.
Fix a standard enumeration $(\Phi_e)_{e\in\omega}$ of oracle machines. The
Turing jump of $a$ is $a'=\{e:\Phi_e^a(e)\downarrow\}$, and the join $a\oplus b$
has bits $a(n)$ and $b(n)$ at positions $2n$ and $2n+1$, respectively. For
$n\in\omega$, $2^n$ denotes the binary strings of length $n$, and
$v\restriction n$ is the initial segment of $v$ of length $n$.

For a fixed parameter $a$, write $u\leq_{\ttrel{a}}v$ if, given $e$, an
$a$-oracle algorithm produces an integer $n_e$ and a complete Boolean table
$q_e:2^{n_e}\to\{0,1\}$ such that $u(e)=q_e(v\restriction n_e)$. We write
$u\equiv_{\ttrel{a}}v$ when both reductions hold.

A predicate is arithmetical in $a$ if it can be defined using number quantifiers
and oracle $a$. A predicate is $\Sigma^1_1(a)$ if it has the form
$\exists Y\,\theta(a,Y,\ldots)$ with $\theta$ arithmetical in the indicated
parameters. We write $\Sigma^0_1(a)$ for predicates r.e. in $a$. Write
$x\leq_h a$ for hyperarithmetic reducibility and $\HYP_a$ for the class of
reals hyperarithmetic in $a$. In particular, $\HYP=\HYP_\varnothing$.

Kreisel's basis theorem states that whenever $x\notin\HYP$ and
$C\subseteq\omega^\omega$ is a nonempty $\Sigma^1_1$-set, there is a $c\in C$
with $x\nleq_h c$ (see \cite[Theorem~2.5.6]{chong-yu}). We use its relativization
to a fixed real $a$.

\begin{theorem}[Kreisel's basis theorem, relativized]\label{thm:kreisel}
If $x\nleq_h a$ and $C\subseteq\omega^\omega$ is a nonempty $\Sigma^1_1(a)$-set,
then some $c\in C$ satisfies $x\nleq_h a\oplus c$.
\end{theorem}

The proof of Theorem~\ref{thm:woodin-tt} has two parts. We first construct $g$
with $g'\leq_{\ttrel{g}}x$. Then we apply the Friedberg--Mohrherr jump inversion
theorem to this inequality.

Let $D_n$ consist of all Boolean tables with domain $2^n$, and let
$D=\bigsqcup_{n\in\omega}D_n$, with each table tagged by its arity. Fix a
computable coding of $D$ by integers. For $q\in D_n$ and $y\in 2^\omega$, put
$q(y)=q(y\restriction n)$. For $A\subseteq D$ set
\[
  d_n(A)=\frac{|A\cap D_n|}{|D_n|},\qquad
  d(A)=\limsup_{n\to\infty}d_n(A).
\]
Call $A$ positive if $d(A)>0$. The sets with $d(A)=0$ form an ideal $I$, since
$d_n(A\cup B)\leq d_n(A)+d_n(B)$. For $y\in 2^\omega$ and $b\in\{0,1\}$,
write $A_b(y)=\{q\in A:q(y)=b\}$.

\begin{lemma}\label{lem:exceptional-tables}
If $A$ is positive, then, for each $b\in\{0,1\}$, the set
$E_b(A)=\{y\in 2^\omega:A_b(y)\in I\}$ is finite and all its members belong to
$\HYP_A$. In particular, if $x\nleq_h A$, then both $A_0(x)$ and $A_1(x)$ are
positive.
\end{lemma}

\begin{proof}
Suppose $y_1,\ldots,y_k$ are distinct members of $E_b(A)$. For all sufficiently
large $n$ the strings $y_j\restriction n$ are distinct. Exactly a fraction
$2^{-k}$ of the tables in $D_n$ take the value $1-b$ at all these strings.
Every table in $A\cap D_n$ either belongs to this fraction or lies in some
$A_b(y_j)$. Thus $d_n(A)\leq 2^{-k}+\sum_{j=1}^k d_n(A_b(y_j))$ and hence
$d(A)\leq 2^{-k}$. Since $d(A)>0$, this bounds $k$.

Membership in $E_b(A)$ is arithmetical in $A$ and the candidate real $y$. For
any $y\in E_b(A)$ there is a finite initial segment $\sigma$ isolating $y$ in
this finite set. So $y\leq_h A$.
\end{proof}

A tree rooted at $s$ consists of finite strings in $D^{<\omega}$ that extend
$s$, contains $s$, and is closed under intermediate initial segments down to
$s$. For $t\in T$ write
\[
  \Succ_T(t)=\{q\in D:t\concat q\in T\},\qquad
  T_t=\{v\in T:t\preceq v\}.
\]
We call $T$ positively branching if $\Succ_T(t)$ is positive at every $t\in T$.
If $W\subseteq D^{<\omega}$ is closed under extension, say that $W$ is
unavoidable in $T$ at $s$ if every positively branching subtree of $T$ rooted
at $s$ contains a node in $W$.

\begin{lemma}\label{lem:unavoidable}
Let $T$ be positively branching with root $s$. Let $B_W(T,s)$ consist of
those $q\in\Succ_T(s)$ for which some positively branching subtree of
$T_{s\concat q}$ rooted at $s\concat q$ is disjoint from $W$. If $W$ is
unavoidable in $T$ at $s$, then $B_W(T,s)\in I$.
\end{lemma}

\begin{proof}
If $s\in W$, extension closure gives $B_W(T,s)=\varnothing$. Otherwise, if
$B_W(T,s)$ were positive, choose one witnessing subtree above each $s\concat q$
for $q\in B_W(T,s)$. Their union together with $s$ would be a positively
branching subtree rooted at $s$ disjoint from $W$.
\end{proof}

For $p=(q_0,q_1,\ldots)\in D^\omega$ let
$g_p=\{\langle e,\ulcorner q_e\urcorner\rangle:e\in\omega\}$, where
$\langle\cdot,\cdot\rangle$ is a fixed recursive pairing.

\begin{proposition}\label{prop:tt-upper}
For each $x\notin\HYP$ there is a $p=(q_e)_{e\in\omega}$ such that
$g_p'(e)=q_e(x)$ for all $e$. Consequently $g_p'\leq_{\ttrel{g_p}}x$.
\end{proposition}

\begin{proof}
Choose uniformly r.e., extension-closed sets $W_e\subseteq D^{<\omega}$ such
that
\begin{equation}\label{eq:halting-witness}
  e\in g_p'\quad\Longleftrightarrow\quad
  (\exists m)\,p\restriction m\in W_e.
\end{equation}

\noindent\textbf{Construction.}
Let $L_e\subseteq D^e$ be the $e$th level of the tree to be constructed.
Stage $e$ acts on all strings $s\in L_e$ and produces $L_{e+1}$. At this
stage we choose one positively branching tree $U_s$ rooted at each $s\in L_e$.
Every later extension of $s$ must lie in $U_s$. For
$s=(q_0,\ldots,q_{e-1})$, put
\[
  P(s)=\{i<e:q_i(x)=1\}.
\]
These are the indices for which an initial segment in $W_i$ will be required.
Start with $L_0=\{\varnothing\}$.

\noindent\textbf{Stage $e$.}
Carry out the following instructions independently for each $s\in L_e$. If
$e=0$, let $T=D^{<\omega}$. Otherwise let $r$ be the immediate predecessor
of $s$ and let $T=(U_r)_s$, the part of the parent's tree rooted at $s$. The
induction hypothesis is that $T$ is positively branching, $x\nleq_h T$, and
each $W_i$ for $i\in P(s)$ is unavoidable in $T$ at $s$. At the root this holds
because $T$ is recursive, $x\notin\HYP$, and $P(\varnothing)$ is empty.

\emph{Choose the tree and the bit at $s$.}
If $T$ has a positively branching subtree rooted at $s$ disjoint from $W_e$,
put $b=0$. The class of codes for such subtrees is arithmetical in $T$. By
Theorem~\ref{thm:kreisel}, choose such a subtree $U_s$ with
$x\nleq_h T\oplus U_s$. If there is no such subtree, put $b=1$ and $U_s=T$.
In this case $W_e$ is unavoidable in $U_s$ at $s$.

\emph{Choose the successors of $s$.}
Set $I=P(s)$ if $b=0$, and $I=P(s)\cup\{e\}$ if $b=1$. Every $W_i$ with
$i\in P(s)$ remains unavoidable at $s$ in the subtree $U_s$. Thus $W_i$ is
unavoidable there for every $i\in I$. With $A=\Succ_{U_s}(s)$, let $C_s$ be
the set of successor tables to be kept, given by
\begin{equation}\label{eq:kept-tables}
  C_s=A_b(x)\setminus\bigcup_{i\in I}B_{W_i}(U_s,s).
\end{equation}
Since $A\leq_T U_s$ and $x\nleq_h U_s$, Lemma~\ref{lem:exceptional-tables}
gives $d(A_b(x))>0$. Each set removed in \eqref{eq:kept-tables} has upper
density zero by Lemma~\ref{lem:unavoidable}. Since $I$ is finite, $d(C_s)>0$.

After making these choices for all $s\in L_e$, put
\[
  L_{e+1}=\{s\concat q:s\in L_e,\,q\in C_s\}.
\]
To check the induction hypothesis for the next stage, fix
$t=s\concat q\in L_{e+1}$. Its inherited tree $(U_s)_t$ is positively
branching and recursive in $U_s$, so $x\nleq_h(U_s)_t$. Since $q(x)=b$,
we have $P(t)=I$. For each $i\in I$, the choice $q\notin B_{W_i}(U_s,s)$
says exactly that $W_i$ is unavoidable in $(U_s)_t$ at $t$. This completes
stage $e$.

\noindent\textbf{Verification.}
Put $S=\bigcup_e L_e$. For $s\in L_e$ we have $\Succ_S(s)=C_s$, so $S$ is
positively branching. Moreover, $S_s\subseteq U_s$ for each $s\in S$.

We now choose a path through $S$ meeting every positive halting requirement.
Start with $\sigma_0=\varnothing$. Given $\sigma_e$, extend it in $S$ to a
string $t=(q_0,\ldots,q_{k-1})$ with $k\geq e+1$. If $q_e(x)=0$, put
$\sigma_{e+1}=t$. If $q_e(x)=1$, then $e\in P(t)$, so $W_e$ is unavoidable
at $t$ in the inherited tree and hence in $U_t$. The tree $S_t$ is a
positively branching subtree of $U_t$ rooted at $t$. It follows that
$S_t\cap W_e\ne\varnothing$. Choose $\sigma_{e+1}\in S_t\cap W_e$.

Let $p=\bigcup_e\sigma_e=(q_e)_{e\in\omega}$. If $q_e(x)=1$, then
$\sigma_{e+1}\in W_e$, so $g_p'(e)=1$ by \eqref{eq:halting-witness}.
If $q_e(x)=0$, put $s=p\restriction e$. At stage $e$ the successor
$s\concat q_e$ was kept with $b=0$, so $U_s$ is disjoint from $W_e$.
Every initial segment of $p$ extending $s$ lies in $U_s$, and extension
closure rules out an earlier initial segment in $W_e$. Thus $g_p'(e)=0$.
\end{proof}

Mohrherr~\cite[Theorem~1]{mohrherr} observed that whenever $0'\leq_{\mathrm{tt}}x$,
Friedberg's jump inversion construction already yields $y$ with
$y'\equiv_{\mathrm{tt}}x$.

\begin{theorem}[Friedberg--Mohrherr]\label{thm:friedberg-mohrherr}
If $a'\leq_{\ttrel{a}}x$, then there is a real $y$ such that
$x\equiv_{\ttrel{a}}(a\oplus y)'$.
\end{theorem}

\begin{proof}[Proof of Theorem~\ref{thm:woodin-tt}]
Given $x\notin\HYP$, Proposition~\ref{prop:tt-upper} supplies $g$ such that
$g'\leq_{\ttrel{g}}x$. Apply Theorem~\ref{thm:friedberg-mohrherr} with $a=g$
to get $y$ with $x\equiv_{\ttrel{g}}(g\oplus y)'$. Set $z=g\oplus y$.
This yields $x\equiv_{\ttrel{z}}z'$.
\end{proof}

\section{The simultaneous relative theorem}
\label{sec:simultaneous-relative}

\begin{theorem}\label{thm:simultaneous-relative}
For any finite list $x_0,\ldots,x_n\notin\HYP$, there is a single real $y$
such that for every $i\leq n$,
\[
   x_i\oplus y\equiv_{\ttrel{y}} y'.
\]
\end{theorem}

We use the finite-family form of Theorem~\ref{thm:kreisel}.
If $C$ is a nonempty $\Sigma^1_1(a)$ class and $x_i\nleq_h a$ for every
$i\leq n$, then some $c\in C$ satisfies $x_i\nleq_h a\oplus c$ for all
$i\leq n$. For an uncountable class this follows by relativizing
\cite[Theorem~2.8]{JananthanSimpson} and repeating the finite list as a
sequence. If $C$ is countable, each member is hyperarithmetic in $a$ by
the effective perfect set theorem.

\begin{proof}[Proof of Theorem~\ref{thm:simultaneous-relative}]
Set $X=\bigoplus_{i\leq n}x_i$. Take tables $q:2^m\to K$, where
$K=\{0,1\}^2$, and use the same normalized densities, now counting all
$K$-valued tables of a given arity. The density-zero sets still form
an ideal. Lemma~\ref{lem:unavoidable} applies to these tables with the
same proof.

We first check the simultaneous replacement for
Lemma~\ref{lem:exceptional-tables}. If $A$ is positive and $x_i\nleq_h A$
for all $i\leq n$, then for any $v\in K$ the set
\[
  \{q\in A:(\forall i\leq n)\ q(x_i)=v\}
\]
is positive. Discard repeated entries in the list for this check, and
let $k$ be the number of distinct entries. Call a $k$-tuple of distinct
reals bad if the tables in $A$ taking value $v$ on every entry have
density zero. If there are $r$ pairwise disjoint bad tuples, then at
sufficiently large arities all $rk$ prefixes are distinct. A fraction
$(1-4^{-k})^r$ of all tables miss the prescribed pattern on every one
of the $r$ tuples. The remaining tables in $A$ belong to a finite union
of sets of density zero. It follows that $d(A)\leq (1-4^{-k})^r$.
Hence, if a bad tuple exists, there is a largest size $r$ of a pairwise
disjoint family of bad tuples. The codes for such families of size $r$
form a nonempty class arithmetical in $A$. By finite-family avoidance,
choose a code $c$ in this class with $x_i\nleq_h A\oplus c$ for all
$i\leq n$. Every entry in the chosen family is computable from $c$,
so the family is disjoint from the set of inputs. If the tuple of
distinct inputs were bad, it would enlarge this family, a contradiction.

Repeat the construction in Proposition~\ref{prop:tt-upper} with the
new tables. The witness sets $W_e$ are defined by the same halting
test~\eqref{eq:halting-witness} for the real $g_p$ coding the new table
sequence. Maintain $x_i\nleq_h T$ for all $i\leq n$ at each inherited
tree $T$. If a same-stem positive subtree $U_s$ avoiding $W_e$ exists,
apply finite-family avoidance to its class of codes with parameter
$T$, and set $b=0$. Otherwise set $b=1$ and $U_s=T$. Read the first
coordinate of $q_j(x_0)$ to identify the earlier positive requirements.
At stage $e$ keep successors $q$ for which $q(x_i)=(b,X(e))$ for all
$i\leq n$, deleting the same finite union of density-zero sets as in
\eqref{eq:kept-tables}. The preceding density argument guarantees
positive branching, and the deletions preserve unavoidability of all
positive requirements. The verification of
Proposition~\ref{prop:tt-upper} then gives a path $p=(q_e)_{e\in\omega}$
for which, writing $g=g_p$,
\[
   q_e(x_i)=\bigl(g'(e),X(e)\bigr)
   \qquad(e\in\omega,\ i\leq n).
\]

With oracle $g$ we can retrieve $q_e$ and its arity before querying an
input real. The first coordinate gives $g'\leq_{\ttrel{g}}x_i$ and the
second gives $X\leq_{\ttrel{g}}x_i$. The join projections give
$x_i\leq_{\mathrm{tt}}X$, so $g'\leq_{\ttrel{g}}X$ and
$x_i\equiv_{\ttrel{g}}X$ for all $i\leq n$.
Apply Theorem~\ref{thm:friedberg-mohrherr} once, with base $g$ and target
$X$, to get $h$ with $(g\oplus h)'\equiv_{\ttrel{g}}X$.
For $y=g\oplus h$, transitivity gives $x_i\equiv_{\ttrel{y}}y'$ for each
$i\leq n$. Also $x_i\oplus y\equiv_{\ttrel{y}}x_i$, since the $y$-column
is available from the parameter. This proves the theorem.
\end{proof}

\section{The hyperjump}\label{sec:hyperjump}

Write $\mathcal O^z$ for Kleene's $\mathcal O$ relative to $z$, and
$\mathcal O=\mathcal O^\varnothing$. At the level of Turing degrees, the
hyperjump analogue holds with the same hypothesis as
Theorem~\ref{thm:woodin-tt} \cite[Theorem~3.1]{JananthanSimpson}.

\begin{theorem}[Slaman, Jananthan--Simpson]\label{thm:hyperjump-join}
For every $x\notin\HYP$ there is a real $z$ such that
\[
 \mathcal O^z\equiv_T x\oplus z\equiv_T z\oplus\mathcal O
       \equiv_T x\oplus\mathcal O.
\]
\end{theorem}

The hypothesis is necessary even for $\mathcal O^z\leq_T x\oplus z$.
Indeed, if $x\in\HYP$, then $x\oplus z\leq_h z$, whereas
$\mathcal O^z\nleq_h z$.

\subsection*{The relative truth-table question}
The analogue of Theorem~\ref{thm:woodin-tt} would give, for every
$x\notin\HYP$, a real $z$ with $x\equiv_{\ttrel{z}}\mathcal O^z$.
The sharpness argument below shows that even
$\mathcal O^z\leq_{\ttrel{z}}x$ can fail for nonhyperarithmetic $x$.
The finite-witness presentation of halting used in
Proposition~\ref{prop:tt-upper} does not carry over directly. For
example, there is an index $e$ such that $e\in\mathcal O^z$ holds
exactly when $z=0^\omega$, by the uniform completeness of the hyperjump for
$\Pi^1_1(z)$ predicates. This is a closed singleton, while the set of
reals with a prefix in a fixed set of finite strings is open.

A one-sided truth-table result follows from Boolean-table forcing.
We first give the forcing facts used here and in the subsequent sections.

Let $\mathbb P$ be the forcing in $L$ consisting of the positively
branching trees on $D$ defined above. The root of a tree is its stem.
An extension of $T$ is a subtree of $T_t$ for some $t\in T$ with root $t$.
An extension is \emph{pure} if it has the same root as $T$. A branch of a
tree includes the finite initial segment given by its stem. Positivity
is arithmetical in the successor set and is absolute between $L$ and $V$.

\begin{lemma}\label{lem:pure-front}
Let $\mathcal E\in L$ be dense open in $\mathbb P$. Each $T\in\mathbb P$ has
a pure extension $U$ and a prefix-free front set $F\in L$ of nodes of $U$ such
that every branch of $U$ passes through a node $t\in F$ and $U_t\in\mathcal E$
for every $t\in F$.
\end{lemma}

\begin{proof}
Work in $L$. Give rank zero to the nodes $t$ for which $T_t$ has a pure
extension in $\mathcal E$. Assign ranks by transfinite recursion, giving
a node a rank at a successor stage if a positive set of its immediate
successors has already received ranks. Continue to a fixed point.

If a node remains unranked, its ranked successors have density zero, so
its unranked successors form a positive set. Starting at that node and
keeping only unranked successors produces a condition. An extension of
this condition in $\mathcal E$ would have an unranked stem, even though
it is a pure extension of the original tree at that stem. This contradicts
the definition of rank zero.

Starting at the stem of $T$, build a subtree $S$ by retaining a positive
set of immediate successors of strictly lower rank at each node of
positive rank and stopping at each node of rank zero. Let $F$ be the
set of terminal nodes of $S$. For each $t\in F$, choose a pure extension
$V_t\subseteq T_t$ in $\mathcal E$, as guaranteed by rank zero. Set
\[
  U=S\cup\bigcup_{t\in F}V_t.
\]
The successor sets of $U$ are those chosen at nonterminal nodes of $S$
and those of the attached trees. They are all positive, so $U$ is a pure
extension of $T$. The set $F$ is prefix-free, so $U_t=V_t\in\mathcal E$
for every $t\in F$. A branch of $U$ avoiding $F$ would stay in $S$ and
give an infinite descending sequence of ranks. Thus $F$ meets every
branch of $U$, including branches outside $L$.
\end{proof}

If $G$ is $L$-generic and $y$ codes its branch, then $L[G]=L[y]$. For a tree $T$
write $\widehat T$ for its closure under initial segments. The order on
$\mathbb P$ is inclusion of these closures. For each $T\in\mathbb P$,
the conditions below $T$ together with the conditions whose stems lie
outside $\widehat T$ form a dense open set. Indeed, if $S$ is not below
$T$, a node of $\widehat S\setminus\widehat T$ can be extended to a node
$t\in S$, and $S_t$ has stem outside $\widehat T$. Genericity now gives
$T\in G$ exactly when $y$ is a branch of $T$, so $G$ is definable from $y$.

\begin{proposition}\label{prop:hyperjump-tt-upper}
In $\mathrm{ZFC}$, there is an ordinal $\alpha<(\omega_1)^L$ such that
for every real $x\notin L_\alpha$ there is a real $z\in L[x]$ with
$\mathcal O^z\leq_{\ttrel{z}}x$. If $x\notin L$ and
$(\omega_2)^L<\omega_1$, there is a witness in $V$ coding a
$\mathbb P$-generic branch over $L$.
\end{proposition}

\begin{proof}
Fix uniformly $z$-recursive trees $R_e^z$ with $e\in\mathcal O^z$
exactly when $R_e^z$ is well-founded. Use a finite fragment of
$\mathrm{ZFC}$ sufficient for Lemma~\ref{lem:pure-front}, its
front-coloring refinement below, and the forcing theorem for the bit
test and the branch name. The fragment also proves that each tree on
$\omega$ has a branch or an ordinal-valued rank and that the top
condition forces this dichotomy.
The bit test is one formula with the integer parameter $e$.
We also include the recursive tree normal form for the fixed
arithmetical predicate used below.

By reflection in $L$, choose a limit $\theta$ such that $L_\theta$
satisfies this fragment. In $L$, take a countable elementary submodel
of $L_\theta$. By condensation its transitive collapse is
$M=L_\alpha$ for some $\alpha<(\omega_1)^L$
\cite[Theorem~12.14 and Lemma~13.17]{Jech}.

If a positive successor set $A$ belongs to $M$, then every member of
$E_b(A)$ belongs to $M$. Indeed, by Lemma~\ref{lem:exceptional-tables}
an actual member $u$ is isolated in $E_b(A)$ by some finite prefix.
The assertion that an exception extends that prefix is
$\Sigma^1_1(A)$, represented by a recursive-in-$A$ tree in $M$.
That tree has a branch in $V$, so it cannot have an ordinal-valued
rank in $M$. It therefore has a branch in $M$. The real extracted
from that branch is the unique exception extending the prefix, by
arithmetical absoluteness, so it is $u$.

For the first claim let $N=M$. Enumerate in $L$ the dense open subsets
of $\mathbb P^M$ belonging to $M$. For the second let $N=L$.
In that case the dense open subsets of $\mathbb P$ in $L$ can be
enumerated in $V$, since by GCH in $L$ there are at most $(\omega_2)^L$
of them. In either case write $(\mathcal E_e)_{e<\omega}$ for the
enumeration and work with the forcing as computed in $N$.

To take a pure extension deciding a bit, use Lemma~\ref{lem:pure-front}
for the dense set of its deciders. Color the front by the decisions and
work backward through its well-founded predecessor tree. At each node
retain a positive set of immediate successors of one color, which
exists since the density-zero sets form an ideal. Every extension of
the resulting tree can be refined to reach a surviving front node.
Thus the resulting pure extension decides the bit.

Start with $T_0=D^{<\omega}$. At stage $e$, take a pure extension with
a front for $\mathcal E_e$, then take a further pure extension $V_e$
deciding whether $R_e^{\dot z}$ is well-founded, where $\dot z$ names
the generic branch code. Let $b_e$ be the decided bit and $A$ the
stem successor set of $V_e$. All exceptions in $E_{b_e}(A)$ belong
to $N$, by the argument for $M$ or by hyperarithmetic closure for
$L$. Since $x\notin N$, choose a successor table $q_e$ with
$q_e(x)=b_e$ and extend the stem by $q_e$.

The branch meets every front, giving an $N$-generic filter $G$.
In $N[G]$, an ordinal-valued rank or a branch witnesses the
decision for $R_e^z$ and remains valid in $V$. Thus
$\mathcal O^z(e)=q_e(x)$. The oracle $z$ gives $q_e$ and its arity
before any queries to $x$. For $N=M$, the model and the dense-set
enumeration belong to $L$, so this construction can be performed
in $L[x]$.
\end{proof}

The countability assumption for the generic witness follows from
$0^\sharp$: the countable elementary initial segment associated to
the first $\omega$ Silver indiscernibles contains $(\omega_2)^L$
\cite[Theorem~9.14]{Kanamori}. A set-forcing collapse over $L$ can
make $(\omega_2)^L$ countable without adding $0^\sharp$
\cite[p.~258]{Hamkins}.

A Cohen extension of $L$ contains no $\mathbb P$-generic branch over
$L$. The arity sequence of such a branch would dominate every
$h\in\omega^\omega\cap L$, since deleting arities at most $h(n)$ at level
$n$ above the stem preserves positivity. For any Cohen name $\dot f$
for a function, assign a fresh $n\geq N$ to each pair $(p,N)$ in $L$,
and extend $p$ to decide $\dot f(n)$ below a chosen value of $h(n)$.
The resulting $h\in L$ witnesses failures of domination beyond every
$N$.

The generic construction has a limitation for the reverse reduction. For any $z$ in a set-forcing extension $L[G]$, we have
$\mathcal O^z\in L[z]\subseteq L[G]$. Hence every real Turing reducible
to $z\oplus\mathcal O^z$ belongs to $L[G]$. In particular, taking
$x=0^\sharp$ rules out the reverse reduction for such a witness $z$,
since set forcing over $L$ cannot add $0^\sharp$
(see Hamkins~\cite[p.~258]{Hamkins}).

\subsection*{The optimal cutoff}

Let $\kappa=\omega_1^*$ be the least recursively inaccessible ordinal, that
is, the least admissible limit of admissible ordinals. Then $\kappa$ is the
least cutoff for the first assertion of
Proposition~\ref{prop:hyperjump-tt-upper}. In other words, it is the
least $\alpha$ for which every real $x\notin L_\alpha$ has a real
$z\in L[x]$ with $\mathcal O^z\leq_{\ttrel{z}}x$.

For the upper bound, Woodin's hyperjump theorem
\cite[Theorem~4.1]{woodin} gives a relative truth-table witness for every
$x\notin L_\kappa$. The existence of such a witness is $\Sigma^1_2(x)$.
One existential real can code $z$ and a branch through $R_e^z$ for
each table output $0$, and one universal real quantifier rules out
branches for all outputs $1$. The totality of the table procedure
is arithmetical in $z$. Shoenfield absoluteness therefore gives a
witness in $L[x]$.

\begin{proof}[Proof of the lower bound]
We first show that if $f\colon\omega\to\omega$ is strictly increasing,
$x=\operatorname{ran}(f)$, and $z'\leq_{\ttrel{z}}x$, then some
$z$-computable function majorizes $f$. Fix a relative truth-table
procedure $\Gamma^z$ for $z'$. Write $u(e)$ for the length of the
input prefix used by the table on input $e$. For each finite binary
string $\sigma$, the relativized recursion theorem gives an index
$e_\sigma$, uniformly in $\sigma$, whose halting bit is
$1-\Gamma^z(\sigma 0^\omega)(e_\sigma)$. If $\sigma$ is an initial segment
of $x$, then $x$ and $\sigma0^\omega$ must differ below $u(e_\sigma)$.
In particular, with $\sigma=x\restriction(f(n)+1)$, their first
difference is at $f(n+1)$. Thus
\[
  f(n+1)< B(f(n)),\qquad
  B(t)=\max\{u(e_\sigma):\sigma\in 2^{t+1}\}.
\]
The function $B$ is $z$-computable. Iterating its nondecreasing
envelope, starting at $f(0)$, gives a $z$-computable majorant of $f$.

Fix $\alpha<\kappa$. Choose an admissible $\beta$ with
$\alpha<\beta<\kappa$, and let $\lambda<\kappa$ be the next admissible
ordinal after $\beta$. We construct a strictly increasing
$f\in L_\lambda$ such that every eventual majorant $h$ of $f$ has
$\omega_1^h>\beta$. Here $\omega_1^h$ denotes the least $h$-admissible
ordinal.

First, if $\nu\leq\kappa$ is admissible, every ordinal below $\nu$ is
countable in $L_\nu$. Otherwise let $\theta<\nu$ be the least ordinal
uncountable there. There is no cofinal sequence in $\theta$ of length
$\omega$ in $L_\nu$. Collection in $L_\nu$ would gather enumerations of
its countable entries, and the canonical constructible well-order
would select an enumeration for each entry, giving an enumeration of
$\theta$. For every $\xi<\theta$, the standard finite definition codes
for $L_\xi$, using formula numbers and finite tuples of ordinals
below $\xi$, make $L_\xi$ countable in $L_\nu$.

It follows that $L_\theta$ is admissible. For $\Delta_0$-Collection,
choose witnesses in the set $L_\theta$ inside $L_\nu$ using the
constructible well-order. The domain is countable in $L_\nu$, so
the constructibility levels of the chosen witnesses are bounded
below $\theta$. The other axioms of $\mathrm{KP}$ hold at this limit
level. For each $\eta<\theta$, use the satisfaction relation for the
set $L_\theta$ in $L_\nu$ to form a countable elementary Skolem hull
containing every ordinal in $\eta+1$. Its ordinals are bounded in
$\theta$. Condensation therefore identifies its transitive collapse
with $L_\rho$ for an admissible $\rho$ with $\eta<\rho<\theta$.
Thus $\theta$ would be an admissible limit of admissibles below
$\kappa$, a contradiction.

In $L_\lambda$ enumerate the trees on $\omega$ in $L_\beta$ as
$(T_i)_{i<\omega}$. Well-foundedness of such a tree is equivalent to
the existence of an ordinal-valued ranking in $L_\beta$. In one
direction a ranking certifies well-foundedness. In the other,
the Kleene--Brouwer ordering of a well-founded tree is a well-order
in $L_\beta$ whose collapse belongs to $L_\beta$. To see the last
assertion, induct externally along the well-order. For each initial
segment, $\Delta_0$-Collection gathers the collapse maps for its
predecessors, and their coherent union gives the next map.
Collection over the whole ordering then gives its collapse.

The bounded test for rankings over the set $L_\beta$ also applies
to the subtree above each node. It thus gives, in $L_\lambda$, the
lexicographically least branch $b_i$ of each ill-founded $T_i$,
by choosing the least successor whose subtree is ill-founded.
For a well-founded $T_i$, set $b_i=0^\omega$. The bounded test and
recursion on $\omega$ give the entire sequence $(b_i)_{i<\omega}$ in
$L_\lambda$. Take $f$ to be a strictly increasing diagonal majorant
of these branches by requiring $f(n)\geq b_i(n)$ for every $i\leq n$.
For instance, take the indicated finite maximum at $n=0$, and also
include $f(n-1)+1$ in the maximum when $n>0$. Put
$x=\operatorname{ran}(f)\in L_\lambda$.

Suppose $h$ eventually majorizes $f$. A tree $T$ in $L_\beta$ is
ill-founded exactly when it has a branch eventually bounded by $h$.
Indeed, its chosen branch has this bound whenever $T$ is ill-founded.
The eventual bound test is arithmetical in $T\oplus h$. It asks
whether there is a finite modification of $h$ such that the
subtree of nodes bounded by that modification has nodes at every
level. K\"onig's lemma gives the equivalence.

Let $\gamma=\omega_1^h$. If $\gamma\leq\beta$, then for each real
$b\in L_\gamma$ all $b$-recursive trees belong to $L_\beta$.
Hence the bounded branch test decides $\mathcal O^b$ arithmetically
in $b\oplus h$. Since $b$ belongs to $L_\gamma[h]$,
this gives $\mathcal O^b\leq_h h$, and therefore
\[
 \omega_1^b<\omega_1^{\mathcal O^b}\leq\gamma.
\]
The strict inequality follows by using $\mathcal O^b$ to form the
ordered sum of all $b$-recursive well-orders. Now every $\eta<\gamma$
has a real code $b\in L_\gamma$ by the countability argument.
This gives $\eta<\omega_1^b<\gamma$. Thus $\gamma$ is an admissible
limit of admissibles below $\kappa$, a contradiction.
It follows that $\omega_1^h>\beta$, and hence $\omega_1^h\geq\lambda$.
In particular,
\[
  x\in L_\lambda\subseteq L_{\omega_1^h}[h],
\]
so $x\leq_h h$.

Taking $h=f$ gives $\omega_1^x=\omega_1^f>\beta$ since $x\equiv_T f$.
If $x$ belonged to $L_\alpha$, the admissibility of $L_\beta$ would
give $\omega_1^x\leq\beta$. Thus $x\in L_\kappa\setminus L_\alpha$.

If $\mathcal O^z\leq_{\ttrel{z}}x$ for some $z$, then
$z'\leq_{\ttrel{z}}x$ by the uniform completeness of $\mathcal O^z$.
The first part of the proof gives a $z$-computable majorant $h$ of
$f$. Consequently $x\leq_h z$, whereas $\mathcal O^z\nleq_h z$.
This contradicts $\mathcal O^z\leq_T x\oplus z$ and proves sharpness.
\end{proof}

\section{The sharp join theorem}\label{sec:sharp-join}

The same Boolean tables can be used to prove a sharp version of the
Posner--Robinson theorem. Shi~\cite{Shi} attributes this version to Woodin
under the hypothesis that every real has a sharp. The construction below
uses only the existence of $0^\sharp$.

\begin{theorem}\label{thm:sharp-join}
Assume that $0^\sharp$ exists. For every real $x\notin L$ there is a real
$y$ such that $y^\sharp$ exists and
\[
 y^\sharp\equiv_T y\oplus 0^\sharp
 \equiv_T x\oplus y\equiv_T x\oplus 0^\sharp.
\]
\end{theorem}

\begin{proof}[Proof of Theorem~\ref{thm:sharp-join}]
Let $(\iota_\alpha)_{\alpha\in\mathrm{Ord}}$ enumerate the Silver
indiscernibles for $L$. The Skolem hull of $\{\iota_j:j<\omega\}$ is
$L_{\iota_\omega}\prec L$ (see Kanamori~\cite[Theorem~9.14]{Kanamori}).
The poset and all its dense subsets in $L$ belong to this hull. Its
conditions are real codes, so the poset and its dense subsets have rank
below $\omega+\omega$ in $L$, and $\iota_\omega$ is inaccessible there. Fix a
recursive enumeration of the Skolem terms in the first $\omega$
indiscernibles. The oracle $0^\sharp$ decides first-order formulas of $L$
with parameters named by such terms, by substituting definitions of the
canonical Skolem functions. In this way it enumerates the dense open
subsets of $\mathbb P$ in $L$, say $(\mathcal E_e)_{e<\omega}$.

Given terms for $T$ and $\mathcal E$, use $0^\sharp$ to choose the first
term naming a pure extension as in Lemma~\ref{lem:pure-front}. For the search,
require in $L$ a prefix-free set $F$ satisfying the lemma, together with
an ordinal-valued rank on the nodes avoiding $F$ that decreases along
proper extensions. This requirement is first-order and guarantees that
the front meets external branches.

Starting with $T_0=D^{<\omega}$, construct a descending sequence of
conditions. At stage $e$, the stem of $T_e$ is
$s_e=(q_0,\ldots,q_{e-1})$. Choose the canonical pure extension $U_e$
for $\mathcal E_e$ and let $A=\Succ_{U_e}(s_e)$.
Partition $A$ into $A^0$ and $A^1$ by dividing $A\cap D_m$ as evenly as
possible in numerical order for each $m$. Since the rounding error is
at most $1/|D_m|$ in the normalized counts, both pieces have density
$d(A)/2>0$. Each piece belongs to $L$. By
Lemma~\ref{lem:exceptional-tables}, the exceptions to either evaluation
bit in either piece are hyperarithmetic in a constructible real and
therefore belong to $L$. As $x\notin L$, we can take the least $q_e$
satisfying
\[
 q_e\in A^{x(e)}\quad\text{and}\quad q_e(x)=0^\sharp(e).
\]
Set $T_{e+1}=(U_e)_{s_e\concat q_e}$.

Let $y$ be the real coding the branch $(q_e)_{e<\omega}$. The descending sequence $(T_e)_{e<\omega}$ generates
an $L$-generic filter $G$. Indeed, the branch meets the front for
$\mathcal E_e$ in $U_e$. Once the stem of a later $T_j$ reaches that
front, $T_j$ lies below its restriction of $U_e$ and hence belongs to
$\mathcal E_e$.

\begin{samepage}
The construction is computable in $x\oplus 0^\sharp$. Moreover,
$y\oplus 0^\sharp$ reconstructs the terms for all the $T_e$ and $U_e$.
It runs the canonical search for $U_e$ and reads $q_e$ directly from
$y$ to continue to $T_{e+1}$. It also recovers $x(e)$ by determining
which half of $A$ contains $q_e$. In the other direction, $x\oplus y$
computes $0^\sharp(e)$ by evaluating $q_e(x)$. Thus
\begin{equation}\label{eq:sharp-joins}
 x\oplus y\equiv_T y\oplus 0^\sharp\equiv_T x\oplus 0^\sharp.
\end{equation}
\end{samepage}

For the sharp calculation, use $L[G]=L[y]$ as shown in
Section~\ref{sec:hyperjump}. The elementary embedding of $L$ obtained
by fixing the first $\omega$
indiscernibles and shifting the remaining indiscernibles fixes
$L_{\iota_\omega}$ pointwise. In particular, it fixes $\mathbb P$ and
all its conditions and lifts to a nontrivial elementary embedding of
$L[G]$ into itself by sending $\tau^G$ to $j(\tau)^G$. The relativized
sharp characterization gives the existence of $y^\sharp$.

For completeness, the tail of the ground-model indiscernibles starting
at $\iota_\omega$ is a class of indiscernibles for $(L[y],\in,y)$.
For each $p\in\mathbb P$, a forcing assertion about the generic branch
and an increasing tuple from this tail is a first-order assertion in
$L$. The parameters for the forcing, the condition, and the canonical
name for the branch have terms using the first $\omega$ indiscernibles.
Thus the ground-model indiscernibility implies that the forcing
assertion is independent of the chosen increasing tail tuple. The
forcing theorem then gives indiscernibility in $L[y]$. Since this tail
and the Silver indiscernibles for $L[y]$ have a common closed unbounded
subclass, the theory evaluated on the tail is $y^\sharp$.

Given $y\oplus 0^\sharp$, reconstruct the descending sequence of
conditions and search it for one forcing the sentence in question or
its negation at a fixed tuple of tail indiscernibles. The search
terminates because the sequence generates $G$. Each test is decidable by
$0^\sharp$: translate the sentence into its first-order forcing formula
and use indiscernibles after all those used in the terms for its ground
parameters. Only the order of this finite tuple is needed for the
$0^\sharp$ query. Hence $y^\sharp\le_T y\oplus 0^\sharp$. Conversely,
$y^\sharp$ computes $y$ by querying the named real and $0^\sharp$ by
relativizing formulas to $L$ on the common indiscernibles. Combining
this with~\eqref{eq:sharp-joins} proves the theorem.
\end{proof}

\section{The \texorpdfstring{$Q_3$}{Q3}-jump}\label{sec:q3-jump}

Yu and Zhu~\cite[Theorem~4.12 in the preprint]{YuZhu} report Woodin's
Turing join theorem for the $Q_3$-jump. Write
\[
 Q_3=\{x:\exists\alpha<\omega_1\ \forall a\
          (\omega_1^a>\alpha\ \Longrightarrow\ x\in\Delta^1_3(a))\},
\]
where $\omega_1^a$ is the least non-$a$-recursive ordinal.
Following Kechris, Martin, and Solovay~\cite[Sections~5--6]{KMSQTheory},
call $j$ a \emph{first nontrivial $\Pi^1_3(z)$-singleton} if $\{j\}$
is lightface $\Pi^1_3(z)$ and $j$ has the least nonzero
$\Delta^1_3(z)$-degree among such singletons.

\begin{theorem}\label{thm:q3-jump}
Assume projective determinacy. For every $x\notin Q_3$, there are
reals $z$ and $j$ such that $j$ is a first nontrivial
$\Pi^1_3(z)$-singleton and
\[
 j\le_{\ttrel{z}}x
 \qquad\text{and hence}\qquad
 j\le_T x\oplus z.
\]
\end{theorem}

\begin{proof}
For a real $w$, let $s_w$ be the canonical real coding $M_1^\sharp(w)$,
using the canonical Skolem-term presentation of the premouse. The code determines
the well-founded premouse, and it can be formed from the premouse and
its base in a transitive model of $\mathrm{ZFC}$. We use the relativized
mouse characterization of the first singleton degree, recorded by
Woodin~\cite[slide~14]{WoodinBasisTalk} (see also
\cite[Section~7]{SteelOutline}). It gives that $s_w$ is a first
nontrivial $\Pi^1_3(w)$-singleton. We will take $j=a:=s_0$.

Let $T_2$ be the Martin--Solovay tree, let $\langle u_i:1\leq i<\omega\rangle$
be the uniform indiscernibles, and put $u_\omega=\sup_i u_i$. Let
$A=L_{\kappa_3}[T_2]$ be the least admissible set containing $T_2$ and
put
\[
  B=A\cap V_{u_\omega}.
\]
By \cite[Theorem~4.10]{ZhuIterates}, $B$
is the universe of $M_{1,\infty}$ cut off at its Woodin cardinal
$u_\omega$. In particular, $B$ satisfies $\mathrm{ZFC}$ and its reals
are the reals of $M_1$, which are exactly $Q_3$
\cite{SteelProjective}, \cite[Theorem~4.4]{WelchRamified}.
Use the Boolean-table forcing $\mathbb P$ of $B$. Its conditions,
its dense open subsets, and its nice names for subsets of $\omega$
have rank below $\omega+\omega$. The direct-limit and top-measure
iteration maps fix this rank segment. In particular, $B$ and $M_1$
have the same $\mathbb P$, dense open subsets, and nice names for
reals, all of which belong to the countable $M_1^\sharp$.

Enumerate the dense open subsets of $\mathbb P$ in $B$. Start with the
tree $D^{<\omega}$. At stage $e$, apply Lemma~\ref{lem:pure-front} in
$B$ to obtain a pure extension with a front for the $e$th dense set.
Its stem successor set $C_e$ is positive. Every exceptional input
for the bit $a(e)$ is hyperarithmetic in $C_e$ by
Lemma~\ref{lem:exceptional-tables}, and hence belongs to $B$.
Since $x\notin Q_3$, choose $q_e\in C_e$ with $q_e(x)=a(e)$
and extend the stem by $q_e$. The resulting branch meets every
front and codes a generic filter $G$ over both $B$ and $M_1$.
Its code $z$ gives $q_e$ and its arity before any query to $x$,
so $a\le_{\ttrel{z}}x$.

We next use the Martin--Solovay tree to show that every
$\Delta^1_3(z)$ real belongs to $B[G]$. We first verify
$\Sigma_1$-separation over $A$ on domains $d\in B$. Approximate a
$\Sigma_1(A)$ subset of $d$ by bounding its witnesses in successive
levels of $L[T_2]$. The approximations are increasing and uniformly
$\Delta_1$ over $A$. If they never stabilize, fix a well-order of
$d$ in $B$ and let $\nu$ be the Hartogs ordinal of $d$ in $B$.
By admissible recursion of length $\nu$ in $A$, start each step at
the supremum of the previous stages, find the first stage with a
strictly larger approximation, and take its least new element.
This gives an injection $\nu\to d$ in $A$. The injection has rank
below $u_\omega$, so it belongs to $B$, a contradiction. Thus
the approximations stabilize, and the separated set is in $B$.
Taking complements also gives $\Pi_1$-separation on these domains.

Every dense subset of $\mathbb P$ that belongs to $A$ has rank below
$u_\omega$. The separation just proved also puts in $B$ every dense
open subclass of $\mathbb P$ that is a union of a $\Sigma_1(A)$ class
and a $\Pi_1(A)$ class. Thus $G$ meets the genericity requirements
for Mathias's admissible forcing theorem
\cite[Theorem~10.17]{MathiasProvident}. In particular, $A[G]$ is
admissible and contains $T_2$ and $z$, so it contains
$A_z:=L_{\kappa_3^z}[T_2,z]$, the least admissible set containing
$T_2$ and $z$. By the Becker--Kechris--Martin representation
\cite{BeckerKechrisTreeSets,KechrisMartinPiThreeII},
\cite[Theorem~2.1]{ZhuIterates}, the $0$-bits and the $1$-bits of a
$\Delta^1_3(z)$ real have $\Sigma_1$ definitions over $A_z$ with
parameters $T_2,z$. Hence that real belongs to $A_z$ by
$\Delta_1$-separation.

If $r\subseteq\omega$ belongs to $A[G]$, take an $A$-name $\tau$ for
$r$. The relation
\[
 E=\{(p,n)\in\mathbb P\times\omega:
       p\Vdash_{\Delta_0}^{A}\check n\in\tau\}
\]
is $\Sigma_1$-definable over $A$
\cite[Theorems~4.17 and~10.17]{MathiasProvident}.
Since $\mathbb P\times\omega\in B$, we have $E\in B$ by the
separation argument. In $B$, turn $E$ into a name by including
$(\check n,p)$ for every $(p,n)\in E$. By the bounded truth lemma
this name evaluates to $r$, so $r\in B[G]$.

Let $\delta$ be the Woodin cardinal of $M_1$. The forcing
$\mathbb P$ has size at most $2^{\aleph_0}$ in $M_1$, so it has
size below $\delta$ and preserves the uncountability of $\delta$
in $M_1[G]$. The code $a$ yields a well-order of type $\delta$
by decoding the Woodin cardinal of $M_1^\sharp$, which is fixed
by the top-measure iteration. Thus $a\notin M_1[G]$. The two
generic extensions have the same reals by their agreement on
nice names. It follows that $a\notin B[G]$ and therefore
$a\notin\Delta^1_3(z)$. The parameter-free $\Pi^1_3$ definition
of $\{a\}$ also gives a $\Pi^1_3(z)$ definition.

To see that $a$ is first, put $b=s_z$. By the well-relativization
of $M_1^\sharp$ \cite[Section~3]{SteelZobleReflection}, the sharp over
a transitive base belongs to any transitive model of $\mathrm{ZFC}^-$
containing the sharp over a larger transitive base of which the
first base is an element. Use the natural transitive-base presentation
of the $z$-premouse, for example over $V_\omega\cup\{z\}$, and a fixed
finite base in $V_\omega$ for the unrelativized sharp. Applying this
in a sufficiently large $H_\theta^{L[b,z]}$ gives $a\in L[b,z]$.
The reals of $L[b,z]$ belong to $Q_3(b\oplus z)$ because
$L[b,z]\subseteq M_1(b\oplus z)$. Kechris, Martin, and
Solovay's initial-segment theorem~\cite[Section~5]{KMSQTheory}
implies that a $\Pi^1_3(b\oplus z)$-singleton in $Q_3(b\oplus z)$
is $\Delta^1_3(b\oplus z)$. Thus $a\in\Delta^1_3(b\oplus z)$.
Since $b$ has the least nontrivial singleton degree relative to $z$
and $a$ is nontrivial relative to $z$, they have the same
$\Delta^1_3(z)$-degree. This proves the theorem with $j=a$.
\end{proof}

\subsection*{Dependence on the representative}
Use $a=s_0\notin Q_3$ and $b=s_z$ as in the proof. The
well-relativization argument gives $a\in\Delta^1_3(b\oplus z)$
for every $z$. Put $K(z)=(z\oplus(a\oplus b))'$. From a candidate
jump code, recover the proposed $a$ and $b$ columns by fixed
computable projections from the jump. Check the $\Pi^1_3(z)$
singleton definitions of both columns, and check arithmetically
that the candidate is the jump of their join with $z$. These
conditions define $\{K(z)\}$ as a $\Pi^1_3(z)$ singleton.
Moreover, $K(z)\in\Delta^1_3(b\oplus z)$ and $b\le_T K(z)$.
Thus $K(z)$ also has the first nontrivial $\Delta^1_3(z)$-degree.
For $x=a$, however, every $z$ satisfies
\[
 x\oplus z<_T (x\oplus z)'\le_T K(z).
\]
Thus a preassigned representative of the first nontrivial singleton
degree can fail the conclusion even for ordinary Turing reducibility.

\section{The \texorpdfstring{$Q_{2n+1}$}{Q(2n+1)}-jump}\label{sec:higher-q-jump}

For $n\geq 1$, the reals in $Q_{2n+1}$ are those that are $\Delta^1_{2n+1}$
in every real code for some countable ordinal
\cite[Section~2]{KechrisCountableOrdinals}. The relative version
$Q_{2n+1}(z)$ uses $\Delta^1_{2n+1}(w\oplus z)$ for each code $w$.
As in Section~\ref{sec:q3-jump}, the jump relative to $z$ is represented
by a lightface $\Pi^1_{2n+1}(z)$-singleton in the least nonzero
$\Delta^1_{2n+1}(z)$-degree of such singletons
\cite[Sections~5--6]{KMSQTheory}.

\begin{lemma}[Real capture after small forcing]\label{lem:strategy-capture}
Assume projective determinacy. Let $\mathcal N$ be a countable
non-dropping normal iterate of $M_m^\sharp$, and let $\delta$ be a
Woodin cardinal of $\mathcal N$ above a bound on the extender indices
used in the iteration. The trivial iteration is allowed. Let $N$
be obtained by iterating the active measure of $\mathcal N$ out
of the universe. Let $H$ be generic over $N$ for a poset $\mathbb R_0$
of $N$-rank below $\delta$. For every real $w$ there is a countable
non-dropping continuation inducing an elementary map $i:N\to N^*$.
The map lifts to $N[H]\to N^*[H]$ and fixes the reals of $N[H]$.
There is in $V$ a $\operatorname{Coll}(\omega,i(\delta))$-generic filter
$K$ over $N^*[H]$ such that $w\in N^*[H][K]$. The extender indices
in the continuation are bounded by $i(\delta)$.
\end{lemma}

\begin{proof}
Let $\kappa$ be the critical point of the active measure of $\mathcal N$.
The models $N$ and $\mathcal N$ agree below $\kappa$. Choose a cutoff
below $\delta$ above the earlier extender indices and above the ranks of
the poset and its dense subsets. Woodin's genericity iteration over
small forcing, in Steel's collapse formulation
\cite[Lemma~7.16]{SteelOutline}, captures $w$ at the image of $\delta$.
It uses total extenders with critical points above the cutoff and
indices below the successive images of $\delta$
\cite[Lemma~4.4]{DoeblerSchindler}.

For the strategy needed in this application, take a real $c$ coding
the original sharp, its countable iteration history, $H$ and $w$.
Schlicht's iterability argument
\cite[Lemmas~2.37, 2.38 and~2.44]{SchlichtThin} gives a normal
$(\omega_1+1)$-strategy for the original sharp inside a sufficiently
high finite mouse $M_k(c)$, which agrees with the ambient strategy
on the coded history. The cutoff makes the new tree a normal
continuation of that history. Applying Steel's lemma in the auxiliary
model gives a non-dropping continuation with last countable mouse
$\mathcal N^*$ and a collapse generic over $\mathcal N^*[H]$ containing
$w$. The continuation is countable in $V$ and follows the ambient
strategy.

Copy the continuation through the top-measure iterations. The
top-measure maps fix the extenders used in the continuation,
and the corresponding ultrapower maps commute. Taking limits gives
the proper-class map $i:N\to N^*$. The cutoff ensures that the poset
and its dense subsets are fixed, so $i$ lifts over the same $H$.
The models $\mathcal N^*$ and $N^*$ agree below the new top critical
point, which is above $i(\delta)$. Names for dense subsets of the
collapse in $N^*[H]$ can be taken below that critical point.
Thus the collapse generic over $\mathcal N^*[H]$ is generic over
$N^*[H]$. The new extender indices are bounded by $i(\delta)$,
and the lifted map fixes the reals in its domain.
\end{proof}

\begin{lemma}[Projective truth by iterated collapse]\label{lem:iterated-collapse}
Assume projective determinacy. Let $N$ be obtained by iterating the
active measure of a countable non-dropping normal iterate of
$M_m^\sharp$ out of the universe. Let
$\vec\delta=(\delta_0,\ldots,\delta_{\ell-1})$ be an increasing list of
$\ell$ Woodin cardinals of $N$. Let $H$ be generic over $N$ for a
forcing $\mathbb R_0\in N$. If $\ell>0$, suppose that $\mathbb R_0$
has rank below $\delta_0$ and that the earlier extender indices
are bounded below $\delta_0$.
For each $\Sigma^1_{\ell+2}$ or $\Pi^1_{\ell+2}$ formula
$\varphi(\vec v)$ there is a first-order formula
$\Theta_\varphi(\vec v;\vec\delta)$ such that for real and integer
parameters $\vec v$ in $N[H]$,
\[
 V\models\varphi(\vec v)
 \quad\Longleftrightarrow\quad
 N[H]\models\Theta_\varphi(\vec v;\vec\delta).
\]
\end{lemma}

\begin{proof}
Put $\varphi$ in prenex form with $\ell$ outer real quantifiers and
a $\Sigma^1_2$ or $\Pi^1_2$ matrix. For $\ell=0$ use the matrix itself.
Shoenfield absoluteness applies because $N[H]$ is a transitive
inner model with all ordinals. At the existential step, write
\[
  \varphi(\vec v)=\exists u\,\psi(u,\vec v)
\]
and let
$\Theta_\varphi(\vec v;\vec\delta)$ assert
\[
 1_{\operatorname{Coll}(\omega,\delta_0)}\Vdash
   \exists u\in\omega^\omega\,
   \Theta_\psi(u,\check{\vec v};
                    \check\delta_1,\ldots,\check\delta_{\ell-1}).
\]
A universal quantifier is translated by negating the translation
of its dual existential statement. All forcing assertions here
use the ordinary first-order forcing relation.

If $\exists u\,\psi(u,\vec v)$ holds in $V$, apply
Lemma~\ref{lem:strategy-capture} to an actual witness.
If it fails in $V$, apply the lemma to the zero real. Write $i:N\to N^*$
for the resulting map and $K$ for the collapse generic.
The extension $N^*[H][K]$ is obtained from $N^*$ by the product of
the old poset with $\operatorname{Coll}(\omega,i(\delta_0))$.
If $\ell>1$, the product has rank below $i(\delta_1)$ and the
iteration so far has extender indices bounded by $i(\delta_0)$.
The induction hypothesis therefore computes $\psi(u,\vec v)$
correctly for every real $u$ of $N^*[H][K]$, using the remaining
Woodin cardinals $i(\delta_1),\ldots,i(\delta_{\ell-1})$.
In the true case this extension contains the witness. In the
false case none of its reals is a witness. Thus the existential
sentence inside the forcing assertion has the required
truth value in $N^*[H][K]$. By weak homogeneity, the top collapse
condition forces that truth value over $N^*[H]$. The lifted
embedding fixes $\vec v$ and reflects the forcing assertion to
$N[H]$. For the collapse computation without the initial forcing,
see also \cite[Lemma~1.17]{MSWFiniteMice}.
\end{proof}

In particular, if $G$ is generic over $M_m$ for a poset of rank below
its least Woodin and $z\in M_m[G]$, every $\Delta^1_{m+2}(z)$ real
belongs to $M_m[G]$. Indeed, apply Lemma~\ref{lem:iterated-collapse}
with all $m$ Woodin cardinals to a single projective formula
defining the bits of the real. The resulting first-order formula
uses the same parameters for every bit, so Separation in $M_m[G]$
collects the real.

\Needspace{10\baselineskip}
\begin{theorem}\label{thm:higher-q-jump}
Work in $\mathrm{ZFC}$ and assume projective determinacy.
For $n\geq1$, let $a_n$ be the
canonical real coding $M_{2n-1}^\sharp$. For any real $x$, the
following conditions are equivalent.
\begin{enumerate}
\item $x\notin Q_{2n+1}$.
\item There is a real $z$ such that $a_n$ is a first nontrivial
      $\Pi^1_{2n+1}(z)$-singleton and $a_n\leq_{\ttrel{z}}x$.
\item There are reals $z,j$ such that $j$ is a first nontrivial
      $\Pi^1_{2n+1}(z)$-singleton and $j\leq_T x\oplus z$.
\end{enumerate}
\end{theorem}

\begin{proof}
Put $m=2n-1$ and $a=a_n$. Use the canonical Skolem-term code as in
Section~\ref{sec:q3-jump}. Under projective determinacy the
countable sharps $M_m^\sharp(w)$ exist and are iterable for
every real $w$~\cite[Theorem~2.1]{MSWFiniteMice}. The relativized
mouse identification gives $\mathbb R^{M_m(w)}=Q_{m+2}(w)$,
and the canonical code of $M_m^\sharp(w)$ is a first nontrivial
$\Pi^1_{m+2}(w)$-singleton
\cite{SteelProjective}, \cite[slide~14]{WoodinBasisTalk}.

Assume (1) and use the Boolean-table forcing $\mathbb P$ of $M_m$.
Its conditions are coded by reals. The forcing and its dense open
subsets have rank below $\omega+\omega$ and belong to the countable
$M_m^\sharp$, since the top-measure iteration fixes this rank segment.
Enumerate the dense open sets as $(\mathcal E_e)_{e<\omega}$.
Starting with $D^{<\omega}$, at stage $e$ take a pure extension with
a front for $\mathcal E_e$ using Lemma~\ref{lem:pure-front}.
Its stem successor set $C_e$ is positive. All exceptional inputs
for the bit $a(e)$ are hyperarithmetic in $C_e$ by
Lemma~\ref{lem:exceptional-tables} and hence belong to $M_m$.
Because $x\notin Q_{m+2}$, we can extend the stem by a successor
$q_e\in C_e$ with $q_e(x)=a(e)$. The branch codes an $M_m$-generic
filter $G$ and its real code $z$ gives the full table $q_e$ before
any query to $x$. Thus $a\leq_{\ttrel{z}}x$.

The size of $\mathbb P$ in $M_m$ is at most $2^{\aleph_0}$ and hence
below its first Woodin cardinal $\delta_0$. Therefore $\delta_0$
remains uncountable in $M_m[G]$. The code $a$ gives a well-order of
type $\delta_0$ by presenting the first Woodin of $M_m^\sharp$,
which the top-measure iteration fixes. Thus $a\notin M_m[G]$.
The preceding consequence of Lemma~\ref{lem:iterated-collapse}
gives $a\notin\Delta^1_{m+2}(z)$. The parameter-free singleton
definition of $a$ also defines a $\Pi^1_{m+2}(z)$-singleton.

Let $b$ be the canonical code of $M_m^\sharp(z)$. By Steel--Zoble's
well-relativization theorem~\cite[Section~3]{SteelZobleReflection},
as used in Section~\ref{sec:q3-jump}, the sharp $M_m^\sharp$
belongs to $L[b,z]$. Hence $a\in L[b,z]\subseteq M_m(b\oplus z)$.
The reals of the latter model are $Q_{m+2}(b\oplus z)$.
By Kechris, Martin, and Solovay's initial-segment theorem
\cite[Section~5]{KMSQTheory}, a lightface $\Pi^1_{m+2}(b\oplus z)$-singleton
in $Q_{m+2}(b\oplus z)$ is $\Delta^1_{m+2}(b\oplus z)$.
This gives $a\in\Delta^1_{m+2}(b\oplus z)$. Since $a$ is nontrivial
relative to $z$ and $b$ has the least nontrivial singleton degree,
they have the same $\Delta^1_{m+2}(z)$-degree. This proves (2), and
(2) implies (3).

For (3) $\Rightarrow$ (1), suppose $x\in Q_{2n+1}$. The same countable
ordinal that witnesses this shows that $x\oplus z\in Q_{2n+1}(z)$
for every $z$. This class is downward closed under Turing
reducibility and omits the first nontrivial singleton degree
\cite[Section~5]{KMSQTheory}. Hence $x\oplus z$ cannot compute
any such singleton.
\end{proof}

\end{document}